\documentclass[11pt]{amsart}

\usepackage[T1]{fontenc}
\usepackage{lmodern}
\usepackage{amsmath,amssymb,amsthm,mathtools}
\usepackage[margin=1.15in]{geometry}
\usepackage{xcolor}
\usepackage{xurl}
\usepackage[colorlinks=true,linkcolor=blue!50!black,citecolor=blue!50!black,urlcolor=blue!50!black]{hyperref}

\newtheorem{theorem}{Theorem}
\newtheorem{corollary}[theorem]{Corollary}
\theoremstyle{definition}
\newtheorem{definition}[theorem]{Definition}
\theoremstyle{remark}
\newtheorem*{remark}{Remark}

\DeclareMathOperator{\Diff}{Diff}
\DeclareMathOperator{\Homeo}{Homeo}
\DeclareMathOperator{\interior}{int}
\DeclareMathOperator{\ev}{ev}
\DeclareMathOperator{\id}{id}
\DeclareMathOperator{\Conf}{Conf}
\newcommand{\Sym}{\mathfrak{S}}
\newcommand{\Alt}{\mathfrak{A}}
\newcommand{\Q}{\mathbb{Q}}
\newcommand{\R}{\mathbb{R}}
\newcommand{\Z}{\mathbb{Z}}
\newcommand{\Sk}{\mathcal{S}}
\newcommand{\Fil}{\mathcal{F}}
\newcommand{\lasagna}{\mathcal{S}^2_0}
\newcommand{\gen}[1]{\langle #1\rangle}

\title{Exotic diffeomorphisms of arbitrary finite order on homotopy 4-spheres}
\author{Rustam Sadykov}   

\begin{document}

\begin{abstract}
Assuming the skein-theoretic calculation in the recent OpenAI preprint on
exotic 4-spheres, for every integer $n\ge2$ there exists a
smooth homotopy 4-sphere admitting an orientation-preserving diffeomorphism of
order $n$ that is topologically isotopic to the identity and whose smooth
isotopy class has order exactly $n$. The result answers affirmatively
Problem~4.80 of Konno and Ruberman in the Baykur--Kirby--Ruberman
problem list. Under the same assumption, every finite group embeds in the
exotic mapping class group of some smooth homotopy 4-sphere, and for a suitable smooth homotopy
4-sphere $X$ the alternating subgroup $\Alt_7$ of its exotic mapping class
group cannot be lifted to the diffeomorphism group of $X$.
\end{abstract}

\maketitle

\section{Introduction}

For a closed smooth manifold $X$ let $\Diff(X)$ and $\Homeo(X)$ be its groups
of diffeomorphisms and homeomorphisms. A diffeomorphism is called
\emph{exotic} if it is topologically isotopic to the identity but not smoothly
isotopic to the identity. Sending a diffeomorphism to its
underlying homeomorphism produces a homomorphism
$\pi_0\Diff(X)\to\pi_0\Homeo(X)$ of the groups of smooth and topological
isotopy classes. Let
\[
  E(X)=\ker\bigl(\pi_0\Diff(X)\longrightarrow\pi_0\Homeo(X)\bigr)
\]
denote the \emph{exotic mapping class group}. It consists of the smooth mapping classes represented by
diffeomorphisms that are topologically isotopic to the identity. Problem~4.80 of the problem list~\cite[p.~256]{K3}, proposed by
H.~Konno and D.~Ruberman, asks whether $E(X)$ contains an element of finite
order greater than 2 for some closed simply connected smooth
4-manifold $X$.

The answer is ``yes'' as soon as there is a homotopy 4-sphere $\Sigma$ containing a
closed surface whose skein class is linearly independent of the class of the
empty filling in the rational skein lasagna module
$\Sk(\Sigma)=\lasagna(\Sigma;\varnothing;\Q)$.

\begin{theorem}\label{thm:main}
Let $\Sigma$ be an oriented smooth homotopy 4-sphere, that is, a closed
oriented smooth 4-manifold homotopy equivalent to $S^4$. Let
$F\subset\Sigma$ be a closed, possibly disconnected, smoothly embedded oriented
surface with a chosen normal framing. Suppose that $[\varnothing]$ and $[F]$
are linearly independent over $\Q$ in $\Sk(\Sigma)$. Then for
every $n\ge2$ the orientation-preserving diffeomorphism $r$ of
$X_n=\#^n\Sigma$ constructed in Section~\ref{sec:construction} has order $n$,
and its smooth isotopy class $[r]$ has order $n$ in $E(X_n)$.
\end{theorem}

The idea of the construction is easy to describe. Attach $n$ copies of the
exotic ball $\Sigma\setminus\interior D^4$ to
$S^4\setminus\interior(nD^4)$, and define the diffeomorphism $r$ of the
resulting manifold $X_n$ so that it carries the $i$-th exotic ball in $X_n$
to the $(i+1)$-st, modulo $n$, for each $i$. Since $\Sigma$ is homeomorphic to $S^4$, so is
$X_n$, and $r$ is topologically isotopic to the identity since every
orientation-preserving homeomorphism of $S^4$ is. Smoothly, on the other hand,
the copies $F_0,\dots,F_{n-1}$ of $F$ in the $n$ summands have linearly
independent skein classes in the skein lasagna module $\Sk(X_n)$ by the
connected-sum formula of Manolescu and Neithalath~\cite{MN}. A smooth isotopy
from the identity to $r^j$ would take $F_0$ onto $F_j$ and force
$[F_0]=[F_j]$.

By~\cite[Theorem~1.1(1)]{O}, the hypothesis of Theorem~\ref{thm:main} is satisfied by each homotopy
4-sphere in the selected sequence of~\cite[Theorem~1.1]{O}. We only use the cases
$j=0$ and $j=1$, corresponding to the empty filling and one pair of
oppositely oriented parallel tori.

Under the same hypothesis, $E(X_n)$ also contains larger finite subgroups.

\begin{theorem}\label{thm:sym}
Let $\Sigma$ and $F$ be as in Theorem~\ref{thm:main}, and let $n\ge2$. Let
$\Sym_n$ denote the symmetric group on $n$ letters. Then there
is an injective homomorphism $\Sym_n\to E(X_n)$.
\end{theorem}

Theorem~\ref{thm:sym} concerns subgroups of the exotic mapping class group, while
Theorem~\ref{thm:main} constructs an actual cyclic action.

\begin{corollary}\label{cor:every}
Assuming~\cite[Theorem~1.1(1)]{O}, every finite group $G$ embeds in $E(X)$
for some smooth homotopy 4-sphere $X$. For every $n\ge2$ there is a homotopy
4-sphere admitting an effective smooth action of $\Z/n$ in which every
nonidentity element acts by an exotic diffeomorphism.
\end{corollary}

\begin{corollary}\label{cor:nielsen}
Assuming~\cite[Theorem~1.1(1)]{O}, there is a smooth homotopy 4-sphere whose
exotic mapping class group contains a finite subgroup that cannot be lifted to
its diffeomorphism group.
\end{corollary}

In fact, for $n\ge7$ the subgroup $\Sym_n\subset E(X_n)$ of
Theorem~\ref{thm:sym} is not realized by any smooth action,
assuming~\cite[Theorem~1.1(1)]{O} (see Section~\ref{sec:app}).
The Nielsen realization problem, originally posed by
Nielsen~\cite[\S12, p.~147]{Nie32} for surfaces, asks whether a finite
subgroup of the mapping class group of a smooth manifold can be realized by a
smooth group action. For closed orientable surfaces of genus at least 2 it was answered
affirmatively by Kerckhoff~\cite{Ker83}. In dimension 4, counterexamples
are known, for instance for K3 surfaces~\cite{BK,Ko}.
Corollary~\ref{cor:nielsen} gives counterexamples on homotopy 4-spheres,
with every element of the subgroup topologically isotopic to the
identity.

The main construction and the strategy of the proof were proposed by ChatGPT
(OpenAI). ChatGPT and Claude (Anthropic) were also used in preparing and
revising the manuscript. The author takes full responsibility for the
mathematical content and presentation of the paper.

\section{The cyclic diffeomorphism}\label{sec:construction}

Let $R$ be the restriction to the unit sphere $S^4\subset\R^5$ of the rotation
through $2\pi/n$ in the $(x_1,x_2)$-plane, fixing $x_3,x_4,x_5$. Choose a small
closed round 4-ball $B_0\subset S^4$ about $(1,0,0,0,0)\in S^4$, small enough
that the balls $B_i=R^i(B_0)$, $0\le i<n$, are pairwise disjoint, and put
\[
  C=S^4\setminus\textstyle\bigcup_i\interior B_i .
\]

By a \emph{coordinate ball} in a smooth 4-manifold $M$ we mean a subset of the
form $\kappa^{-1}(B)$, where $\kappa\colon U\to\R^4$ is a smooth chart on an
open set $U\subset M$ and $B$ is a closed round 4-ball contained in
$\kappa(U)$. Let $F\subset\Sigma$ be a closed framed oriented surface in a homotopy
4-sphere as in
Theorem~\ref{thm:main}. Then $\Sigma$ is exotic, since $\Sk(S^4)\cong\Q$
contains no two linearly independent classes. Choose a closed coordinate ball $D\subset\Sigma$ disjoint from $F$
and put $P=\Sigma\setminus\interior D$. For each $i$ let $\iota_i\colon P\to
P_i$ be the identifying diffeomorphism with an oriented copy $P_i$ of $P$.

Choose an orientation-reversing diffeomorphism $\varphi$ from $\partial P$ onto the
component $\partial B_0$ of $\partial C$. Glue each $P_i$ to $C$ by
identifying $\iota_i(x)$ with $R^i\varphi(x)$ for $x\in\partial P$. Then
$X_n\cong\#^n\Sigma$ as oriented manifolds. Define $r\colon X_n\to X_n$ by
\[
  r=R \text{ on } C, \qquad r(\iota_i(x))=\iota_{i+1}(x) \text{ on } P_i,
\]
with indices taken modulo $n$. The two formulas agree on the gluing spheres,
since $R(R^i\varphi)=R^{i+1}\varphi$.

Choose a smooth collar $c_P\colon\partial P\times[0,\varepsilon)\to P$ of
$\partial P$ in $P$ and carry it to each copy $P_i$ by $\iota_i$. Choose a
smooth collar $c_C\colon\partial B_0\times[0,\varepsilon)\to C$ of
$\partial B_0$ in $C$ and carry it to $\partial B_i$ by $R^i$. Use these
collars and the gluing maps $R^i\varphi$ to define the smooth structure near
the $i$-th gluing sphere: for $x\in\partial P$ and $t\in(-\varepsilon,\varepsilon)$,
the point with coordinates $(i,x,t)$ is $\iota_i c_P(x,-t)$ if $t\le0$ and
$R^ic_C(\varphi(x),t)$ if $t\ge0$. In these coordinates $r(i,x,t)=(i+1,x,t)$,
with indices modulo $n$. Thus $r$ is smooth with smooth inverse across every
gluing sphere, and $r$ is an orientation-preserving diffeomorphism. Clearly $r^n=\id$, while for $0<j<n$
the map $r^j$ carries the interior of $P_0$ onto that of $P_j$.

\section{Skein lasagna modules}\label{sec:skein}

We use the skein lasagna modules of Morrison, Walker and Wedrich~\cite{MWW},
built from $\mathfrak{gl}_2$ Khovanov--Rozansky homology. For explicit
formulas we also cite Manolescu and Neithalath~\cite{MN}, who follow the
conventions of~\cite{MWW}. Since the argument in Section~\ref{sec:proof}
works directly with fillings and relations, we recall the definitions in the
form we need.

\subsection{Link homology and lasagna fillings}
A \emph{link} in an oriented 3-manifold $Y$ is a finite, possibly empty, disjoint
union of smoothly embedded circles in $Y$. A link is \emph{framed} if it
carries a normal framing. A \emph{framed oriented link
cobordism} from $L_0$ to $L_1$ is a compact framed oriented surface
$S\subset[0,1]\times Y$, properly embedded and a product near $\partial S$, with oriented boundary
$(-L_0)\sqcup L_1$ and with the prescribed product link framings on its end
collars.

Now let $Y$ be an oriented 3-sphere. The Khovanov--Rozansky homology theory associates with a framed oriented link
$L\subset Y$ its framed $\mathfrak{gl}_2$ Khovanov--Rozansky homology, the
bigraded vector space
\[
  H(Y,L)=\mathit{KhR}_2(Y,L;\Q)=\bigoplus_{h,q\in\Z}H^{h,q}(Y,L),
\]
and with a framed oriented link cobordism $S$ from $L_0$ to $L_1$ a homomorphism
\[
  H(S)\colon H^{h,q}(Y,L_0)\longrightarrow H^{h,\,q-\chi(S)}(Y,L_1)
\]
\cite[\S2.1]{MN}, where $h$ is the homological and $q$ the quantum degree, and $\chi(S)$ is the
Euler characteristic of $S$. A product cylinder induces the identity, and
composition of cobordisms corresponds to composition of homomorphisms. Two
smoothly isotopic framed cobordisms rel boundary induce the same map.

The same holds for surfaces in a ball with several smaller balls removed. Let
$B$ be an oriented standard 4-ball containing pairwise disjoint coordinate
balls $D_1,\dots,D_k$ in its interior. A compact framed oriented surface $S$,
properly embedded in $B\setminus\bigcup_a\interior D_a$ with incoming links
$L_a\subset\partial D_a$ and outgoing link $L\subset\partial B$, and collared as
in Definition~\ref{def:filling}, induces an evaluation map~\cite[\S2.2]{MN}
\[
  \ev_S\colon\bigotimes_{a=1}^k H(\partial D_a,L_a)\longrightarrow H(\partial B,L).
\]
All tensor products are over $\Q$. When $k=0$ the domain is $\Q$.

\begin{definition}[{\cite[Definition~5.3]{MWW}}]\label{def:filling}
Let $W$ be a compact oriented smooth 4-manifold and $L\subset\partial W$ a
framed oriented link. A \emph{lasagna filling} of $(W,L)$ consists of
\begin{itemize}
  \item finitely many pairwise disjoint closed coordinate balls
        $D_a\subset\interior W$,
  \item a compact framed oriented surface $S$ properly embedded in
        $W\setminus\bigcup_a\interior D_a$, with
        $\partial S=L\sqcup\bigsqcup_a(-L_a)$ as oriented manifolds, and
  \item a label $v_a\in H(\partial D_a,L_a)$ of a single bidegree on each ball,
        where $L_a=S\cap\partial D_a$ is oriented as an incoming link in the
        boundary of $D_a$.
\end{itemize}
On a collar of each boundary component the surface is the corresponding link
times an interval, with normal frame pulled back from the frame on that link.

\end{definition}

Let $\Fil(W,L)$ be the free rational vector space on fillings of
$(W,L)$ modulo isotopies, and write
$\gen{G}\in\Fil(W,L)$ for the generator represented by a filling $G$. The \emph{skein
lasagna module} is the quotient
\[
  \lasagna(W;L;\Q)=\Fil(W,L)/\mathcal{R},
\]
where $\mathcal{R}$ is spanned by two kinds of differences~\cite[\S2.2]{MN}.
In both of them we fix a filling $G$ and one of its input balls $D_a$. For a
label $v$ on $\partial D_a$, we write $G(v)$ for the filling that agrees with
$G$ except that the label on $D_a$ is $v$.

The first relation is \emph{linearity in a label}. For $\lambda,\mu\in\Q$ and
labels $v,w$ of the same bidegree on $\partial D_a$, we impose
\[
  \gen{G(\lambda v+\mu w)}-\lambda\gen{G(v)}-\mu\gen{G(w)}.
\]

The second is \emph{substitution in a ball}. Let $K$ be a filling of the
4-ball $D_a$ whose outer link is $L_a$, with the same framing and orientation
as in $G$. Let $S_K$ be the surface of $K$ and $w_b$ the labels on its input
balls. Put
\[
  \ev(K)=\ev_{S_K}\bigl(\textstyle\bigotimes_b w_b\bigr)\in H(\partial D_a,L_a).
\]
Gluing $K$ into $G$ along $\partial D_a$ produces a filling $G\circ_a K$ of
$(W,L)$. Its surface is $S\cup_{L_a}S_K$, its input balls are those of $K$
and those of $G$ other than $D_a$, and every ball keeps its label. We impose
\[
  \gen{G(\ev(K))}-\gen{G\circ_a K}.
\]

We write $[G]$ for the image of $\gen{G}$ in the quotient. Throughout the
paper, we abbreviate $\Sk(W)=\lasagna(W;\varnothing;\Q)$. A closed framed oriented surface
$F\subset\interior W$ is a filling with no input balls, and its image $[F]$ is
its \emph{skein class}. The empty filling, with no surface and no balls,
represents $[\varnothing]$. An orientation-preserving diffeomorphism induces an
isomorphism of the corresponding skein modules.

\subsection{Connected sums}
The one structural result we need is the connected-sum formula of Manolescu
and Neithalath. For closed connected oriented smooth 4-manifolds $W_1$ and
$W_2$ there is a natural isomorphism over $\Q$, induced by disjoint union of
fillings,
\[
  \Sk(W_1)\otimes_\Q\Sk(W_2)\xrightarrow{\ \cong\ }\Sk(W_1\#W_2),\qquad
  [G_1]\otimes[G_2]\longmapsto[G_1\sqcup G_2].
\]
Here $G_i$ is a filling of $W_i$ with empty outer link. The surface of $G_i$
may have boundary on its own input spheres. We may choose representatives $G_1$, $G_2$ of $[G_1]$, $[G_2]$ that miss the closed 4-ball removed to form the connected
sum~\cite[Proposition~2.1]{MN}, so that the disjoint union makes sense in
$W_1\#W_2$. The isomorphism is~\cite[Corollary~7.3]{MN}.

\section{The tori in the spheres of \texorpdfstring{\cite{O}}{[O]}}\label{sec:examples}

Let $\Sigma$ be a member of the selected sequence of homotopy 4-spheres
in~\cite[Theorem~1.1]{O}
(see~\cite[Propositions~2.3 and~3.3]{O}), and let $T=T^2\times\{0\}$ be the torus of
\cite[Theorem~1.1(1)]{O}, with tubular neighbourhood $T^2\times D^2$. Write
$(s,t)$ for oriented coordinates on $D^2$, and orient $T$ so that its
orientation followed by that of $D^2$ is the orientation of $\Sigma$. For
distinct points $p_+,p_-\in\interior D^2$, let $F$ be the union of
$T^2\times\{p_+\}$, oriented as $T$ with normal frame $(\partial_s,\partial_t)$,
and $T^2\times\{p_-\}$, oriented as $-T$ with normal frame
$(\partial_s,-\partial_t)$. This is the framing convention
of~\cite[Theorem~1.2]{O}, where one normal vector is reversed together with the
orientation. The surface $F$ is the pair of parallel tori counted by $j=1$
in~\cite[Theorem~1.1(1)]{O}, while $j=0$ is the empty surface. In particular,
that theorem asserts that $e=[\varnothing]$ and $u=[F]$ are linearly
independent in $\Sk(\Sigma)$, so $(\Sigma,F)$ satisfies the hypothesis of
Theorem~\ref{thm:main}.

\section{Proof of Theorem~\ref{thm:main}}\label{sec:proof}

Let $(\Sigma,F)$ be as in Theorem~\ref{thm:main}, and keep the notation of
Section~\ref{sec:construction}.

\subsection{Topological isotopy}\label{sec:topiso}
By the topological 4-dimensional Poincar\'e conjecture, $\Sigma$ is
homeomorphic to $S^4$~\cite[Corollary~7.1B]{FQ}. Hence $X_n=\#^n\Sigma$ is
homeomorphic to $\#^nS^4=S^4$, and in particular it is simply connected. By
Quinn's theorem~\cite[Theorem~1.1]{Q}, whose proof is completed
in~\cite[\S1.3]{GGHKP}, the natural map
\[
  \pi_0\Homeo^+(X_n)\longrightarrow\operatorname{Aut}\bigl(H_2(X_n;\Z),\lambda_{X_n}\bigr)
\]
is an isomorphism, where $\lambda_{X_n}$ is the intersection form. Since
$H_2(X_n;\Z)=0$, every orientation-preserving homeomorphism of $X_n$ is
topologically isotopic to the identity. In
particular, $r$ is topologically isotopic to $\id_{X_n}$.

\subsection{Exact smooth order}
As in Section~\ref{sec:examples}, write $e=[\varnothing]$ and $u=[F]$ in
$\Sk(\Sigma)$. Let $F_i=\iota_i(F)\subset P_i$, with the framing and
orientation carried over from $F$, so that $r(F_i)=F_{i+1}$ as framed oriented
surfaces. As a filling of $X_n$, $F_i$ is the disjoint union of the filling
$F$ of the $i$-th summand and the empty filling of $C$ and of all the other
summands.

We compute the classes $[F_i]$ by applying the connected-sum isomorphism of
Section~\ref{sec:skein} successively at the $n$ gluing spheres. The central
$S^4$ contributes $\Sk(S^4)$, which we identify with $\Q$ via
$[\varnothing]\mapsto1$ (\cite[Proposition~1.6]{MN}
and~\cite[Example~5.6]{MWW}). Under the resulting isomorphism
$\Sk(X_n)\cong\Sk(\Sigma)^{\otimes n}$, with the factors numbered
$0,\dots,n-1$, the class $[F_i]$ corresponds to
\[
  v_i=e\otimes\dots\otimes e\otimes u\otimes e\otimes\dots\otimes e,
\]
with $u$ in the $i$-th slot. Since $\{e,u\}$ extends to a
basis of $\Sk(\Sigma)$, the vectors $v_i$ are distinct members of the
corresponding tensor-product basis. Hence $[F_0],\dots,[F_{n-1}]$ are linearly
independent in $\Sk(X_n)$.

Suppose now that $h_t$ were a smooth isotopy from $\id_{X_n}$ to $r^j$ for some
$0<j<n$. Then $h_t(F_0)$, with the transported orientations and normal
framings, would be an isotopy of fillings from $F_0$ to $F_j$, and by the
definition of the skein module this would imply $[F_0]=[F_j]$, contradicting
independence. Since $r^n=\id$, the smooth mapping class $[r]$ has order
exactly $n$, and by Section~\ref{sec:topiso} it lies in $E(X_n)$. This
completes the proof of Theorem~\ref{thm:main}. \qed

\begin{remark}
In~\cite[\S1]{O} it is noted that it is not known whether the classes
of~\cite[Theorem~1.1(1)]{O} remain independent after connected sum with an
arbitrary homotopy 4-sphere. If
$e=[\varnothing]$ and $u=[F]$ are independent in $\Sk(\Sigma)$ and $Y$ is a
closed connected oriented 4-manifold, then under the connected-sum isomorphism of
Section~\ref{sec:skein} their images in $\Sk(\Sigma\#Y)$ correspond to
\[
  e\otimes[\varnothing_Y]\qquad\text{and}\qquad u\otimes[\varnothing_Y],
\]
and these are independent provided that $[\varnothing_Y]\ne0$. In our
construction every summand is either a copy of $\Sigma$, where
$[\varnothing]=e\ne0$ by hypothesis, or the central $S^4$, where
$[\varnothing]\ne0$ since $\Sk(S^4)\cong\Q$.
\end{remark}

\section{Permutation mapping classes}\label{sec:perm}

In this section we index the summands by $1,\dots,n$. We construct a family
of connected sums parametrized by the unordered configuration space of $n$
points in $\R^4$. A similar
configuration-space family, of blowups of $S^4$, is used by
Baraglia~\cite[Theorem~4.1]{Ba} to split the projection
$\pi_0\Diff^+(X)\to\pi_0\Diff^+(X)/T(X)$ for $X=\#^n\mathbb{CP}^2$, where
$T(X)$ is the Torelli group. In our family the permutations
act trivially on homology, and we distinguish them by skein classes. Let
\[
  C_n=\Conf_n(\R^4)=\{(p_1,\dots,p_n)\in(\R^4)^n: p_i\ne p_j\text{ if }i\ne j\}.
\]
The complement of $C_n$ in $(\R^4)^n$ is a finite union of linear subspaces
of codimension 4. Hence $C_n$ is simply connected. The free action of
$\Sym_n$ by permutation of the coordinates gives a regular covering
$C_n\to B_n=C_n/\Sym_n$ with $\pi_1(B_n)\cong\Sym_n$.

\subsection{The family of connected sums}
Choose a smooth positive function $a$ on $C_n$ that is
invariant under permutations of $p_1,\dots,p_n$ and such that the distance
between any two points $p_i$ and $p_j$ of $p=(p_1,\dots,p_n)$ is at least
$4a(p)$. For example, set
\[
  a(p)=\frac14\Bigl(1+\sum_{i<j}|p_i-p_j|^{-2}\Bigr)^{-1/2}.
\]
For each $i$, define a parametrized coordinate ball centered at $p_i$ with
radius $a(p)$ by
\[
  b_{p,i}\colon D^4\longrightarrow\R^4\subset S^4,\qquad b_{p,i}(z)=p_i+a(p)z,
\]
where $D^4$ is the closed unit ball and $z$ ranges over $D^4$. The balls are pairwise disjoint, and the
same formulas define disjoint extended balls for $|z|\le3/2$.

Choose an orientation-preserving diffeomorphism
$\phi\colon\partial P\to S^3=\partial D^4$, where both boundaries have their
induced boundary orientations. As a map to the boundary of the complement of
the ball in $S^4$, the composite $b_{p,i}\circ\phi$ is orientation-reversing,
as required for the oriented connected sum.

Remove $\interior b_{p,i}(D^4)$ from $S^4$ for all $i$, and glue a copy
$P_i$ of $P$ to the $i$-th sphere by $b_{p,i}\circ\phi$. We perform the gluing
using a fixed collar of $\partial P$ and the radial collars of the coordinate
balls. Since these collars depend smoothly on the configuration, the
resulting manifolds form a smooth family over $C_n$. The resulting manifold $X_p$ is a model for $X_n$, and the
identification $P\to P_i$ determines a framed oriented surface
$F_i\subset\interior P_i$ corresponding to $F$. The argument of
Section~\ref{sec:proof} shows that $[F_1],\dots,[F_n]$ are linearly
independent in $\Sk(X_p)$, and that every orientation-preserving
homeomorphism of $X_p$ is topologically isotopic to the identity.

As the configuration $p$ varies in $C_n$, the connected sums $X_p$ fit
together into a smooth fiber bundle $\widetilde{\mathcal X}_n\to C_n$ whose
fiber over $p$ is $X_p$. More precisely, $\widetilde{\mathcal X}_n$ is the
union of the smooth manifold
\[
  \bigl\{(p,x) : p\in C_n,\ x\in S^4\setminus\textstyle\bigcup_i\interior b_{p,i}(D^4)\bigr\},
\]
which is the complement of the moving open balls in $C_n\times S^4$, and the
$n$ copies of $C_n\times P$, glued by the maps just specified.

The projection $\widetilde{\mathcal X}_n\to C_n$ is a smooth fiber bundle
with local trivializations which are the identity in the $P$ coordinates on
all the attached pieces.

Permuting the entries of a configuration changes the numbering of the balls
but leaves their positions, radii and parametrizations unchanged.
Consequently, for each permutation $\sigma$, there is a canonical
diffeomorphism $X_p\to X_{\sigma p}$. These diffeomorphisms define a smooth action of $\Sym_n$
on $\widetilde{\mathcal X}_n$. The action is free since the induced action on
$C_n$ is free. Taking
the quotient gives a smooth fiber bundle
\begin{equation}\label{eq:bundle}
  X_n\longrightarrow\mathcal X_n=\widetilde{\mathcal X}_n/\Sym_n\longrightarrow B_n.
\end{equation}

\subsection{Monodromy and injectivity}
Choose a base configuration and label its points by $1,\dots,n$. The bundle~\eqref{eq:bundle} gives a monodromy homomorphism
\[
  m\colon\Sym_n\cong\pi_1(B_n)\longrightarrow\pi_0\Diff^+(X_n).
\]
Transport along a loop moves the attached copies of $P$ by the identity in
their $P$ coordinates. Consequently, $m(\sigma)_*[F_i]=[F_{\sigma(i)}]$. Since the classes $[F_i]$
are linearly independent, they are distinct, so $m(\sigma)=\id$ implies
$\sigma=\id$. Thus $m$ is injective. Its image lies in $E(X_n)$ by
Section~\ref{sec:topiso}. This proves Theorem~\ref{thm:sym}.

\section{Applications}\label{sec:app}

\begin{proof}[Proof of Corollary~\ref{cor:every}]
Take $\Sigma$ as in Section~\ref{sec:examples}, and for $|G|\ge2$ combine Cayley's theorem
$G\subset\Sym_{|G|}$ with Theorems~\ref{thm:sym} and~\ref{thm:main}.
\end{proof}

A finite subgroup $H$ of $\pi_0\Diff(X)$ is said to be \emph{realized} by
diffeomorphisms, or to \emph{lift} to $\Diff(X)$, if there is a homomorphism $s\colon H\to\Diff(X)$ whose
composite with the projection to $\pi_0\Diff(X)$ is the inclusion of $H$.
Such a homomorphism is necessarily injective.

\begin{proof}[Proof of Corollary~\ref{cor:nielsen}]
Let $\Sigma$ be as in Section~\ref{sec:examples}, take $n=7$ in
Theorem~\ref{thm:sym}, and let $H$ be the image of the alternating group
$\Alt_7\subset\Sym_7$ in $E(X_7)$. Assume $H$ is realized by diffeomorphisms.
Then the realizing homomorphism defines a faithful smooth action of $\Alt_7$
on $X_7$. Mecchia and Zimmermann~\cite[Theorem~1.1]{MZ} proved that the only
finite nonabelian simple groups that admit faithful smooth
orientation-preserving actions on integral homology 4-spheres are $\Alt_5$
and $\Alt_6$. Since $\Alt_7$ is simple, this action is
orientation-preserving. Since $X_7$ is an integral homology
4-sphere, such an action of $\Alt_7$ is impossible.
\end{proof}

The same argument shows that the embedded $\Sym_n$ cannot be realized by
diffeomorphisms for any $n\ge7$, since a realization would restrict to its
subgroup $\Alt_7$.

\end{document}